\documentclass[12pt,a4paper]{article}

\usepackage[width=15cm,height=23cm,centering]{geometry}
\usepackage{amsmath,amsthm,amssymb,mathtools}
\usepackage{iftex}
\ifPDFTeX
  \usepackage{marvosym,fontawesome}
  \newcommand{\addressmarker}{\faMapMarker\ }
  \newcommand{\emailmarker}{\Letter\ }
\else
  \newcommand{\addressmarker}{}
  \newcommand{\emailmarker}{}
\fi
\usepackage[hidelinks]{hyperref}
\hypersetup{pdftitle={On continuous cores of free Araki-Woods factors}}

\newtheorem{theorem}{Theorem}[section]

\newtheorem{lemma}[theorem]{Lemma}
\newtheorem{proposition}[theorem]{Proposition}

\theoremstyle{definition}
\newtheorem{definition}[theorem]{Definition}

\theoremstyle{remark}

\numberwithin{equation}{section}
\newcommand{\R}{\mathbb R}
\newcommand{\C}{\mathbb C}
\newcommand{\N}{\mathbb N}
\newcommand{\F}{\mathbb F}
\newcommand{\U}{\mathcal U}
\newcommand{\HH}{\mathcal H}
\newcommand{\K}{\mathcal K}
\newcommand{\B}{\mathcal B}
\newcommand{\ot}{\mathbin{\overline\otimes}}
\newcommand{\op}{\mathrm{op}}
\newcommand{\III}{\mathrm{III}_1}
\newcommand{\ii}{\mathrm i}
\newcommand{\reg}{\mathrm{reg}}
\newcommand{\Prr}{R_{\reg}}
\newcommand{\prr}{\varphi_{\reg}}
\newcommand{\Ad}{\operatorname{Ad}}
\newcommand{\dist}{\operatorname{dist}}
\newcommand{\id}{\mathrm{id}}
\newcommand{\tr}{\operatorname{Tr}}
\newcommand{\FAW}[1]{\Gamma(#1)''}
\newcommand{\core}{\mathrm c}
\newcommand{\Om}{\Omega}
\newcommand{\ph}{\varphi}
\title{On continuous cores of free Araki--Woods factors}
\author{Soham Chakraborty\textsuperscript{1}}
\date{\today}

\begin{document}
\maketitle

\begingroup
\renewcommand\thefootnote{\arabic{footnote}}
\footnotetext[1]{\addressmarker D\'epartement de math\'ematiques et applications,
\'Ecole normale sup\'erieure, 45 rue d'Ulm, 75005 Paris, France.
\emailmarker\texttt{soham.chakraborty@ens.psl.eu}}
\endgroup

\begin{abstract}
We show that a free Araki--Woods factor has continuous core
isomorphic to the stabilized free group factor $L\F \ot\B(\ell^2(\N))$
if and only if it is isomorphic to the free Araki--Woods factor
associated with the left regular representation of $\R$. In particular,
we show that adjoining a one-dimensional trivial summand to the left
regular representation does not change the isomorphism class of the
associated free Araki--Woods factor, answering a question of Houdayer,
Shlyakhtenko and Vaes.
\end{abstract}

\section{Introduction}

In \cite{Shl97}, Shlyakhtenko associated to every orthogonal
representation $U\colon\R\curvearrowright K_\R$ a von Neumann algebra
$\FAW{U}$, called the free Araki--Woods von Neumann algebra, endowed
with its free quasi-free state $\ph_U$. Roughly speaking, the algebra
$\FAW{U}$ is generated on the full Fock space over the complexification
of $K_\R$ by the operators $s(\xi)=\ell(\xi)+\ell(\xi)^*$, where
$\ell(\xi)$ is the left creation operator and $\xi$ runs through a real
subspace determined by $U$ (see Section~\ref{subsec:faw}). The modular automorphism
group of $\ph_U$ is given by $\sigma_t^{\ph_U}(s(\xi))=s(U_t\xi)$.

For the trivial representation on $\R^n$, we recover Voiculescu's
free Gaussian construction of $L(\F_n)$ with its canonical trace
\cite{Voi85}. As soon as $U$ is nontrivial, $\FAW{U}$ is a factor of
type III. In either case, direct sums of representations give rise
to free products with respect to the free quasi-free states. In this
sense, free Araki--Woods factors are the natural type III analogues of
free group factors. Houdayer and Ricard \cite{HR11} showed that free
Araki--Woods factors have no Cartan subalgebra. Boutonnet, Houdayer
and Vaes \cite{BHV18} subsequently proved strong solidity, extending
to this setting the theorem of Ozawa and Popa \cite{OP10} for free
group factors.

Write $\FAW{\mu,m}$ for $\FAW{U}$, where $\mu$ and $m$ denote the
spectral measure and multiplicity function of the complexification
of $U$. Only the measure class of $\mu$ matters and, when taking
convolution powers, we always choose a finite representative.
For nontrivial almost periodic representations, Shlyakhtenko
\cite[Theorem~6.6]{Shl97} showed that the subgroup of $(\R,+)$ generated by the
atoms of $\mu$ is a complete isomorphism invariant. Beyond the
almost periodic case, he constructed a continuum of pairwise
non-isomorphic examples and showed that Connes' $\tau$-invariant
does not suffice for classification \cite{Shl04}.

One difficulty in the classification problem is that an isomorphism
between two free Araki--Woods factors need not preserve the free
quasi-free states. In \cite[Theorem~A]{HSV19}, Houdayer, Shlyakhtenko
and Vaes showed that if one of the spectral measures has an atom
different from $0$, then the existence of an isomorphism implies the
existence of a state-preserving one. The main ingredient is a
criterion for the unitary conjugacy of corners of two states in terms
of Popa's intertwining of the corresponding copies of $L(\R)$ inside
the continuous core. The point is that one can now recover an
invariant of the factor from the modular operator of the free
quasi-free state. Indeed, on the orthogonal complement of the vacuum
vector, $\Delta_{\ph_U}^{\ii t}$ acts by $\bigoplus_{n\geq1}U_t^{\otimes n}$.
It follows that, under the above assumption on the atoms, the joint
measure class of the convolution powers $\mu^{*n}$, $n\geq1$, is an
isomorphism invariant. This led to the classification of a large
family of free Araki--Woods factors beyond the almost periodic case,
namely those for which $\mu$ has an atom away from $0$ and its
continuous part $\mu_c$ satisfies $\mu_c*\mu_c\ll\mu_c$
\cite[Corollary~B]{HSV19}.

What happens if the only atom of $\mu$ is at $0$? Let $\lambda$ be
Lebesgue measure on $\R$, $\delta_0$ the Dirac measure at $0$ and
$\lambda_\R$ the left regular representation of $\R$. Put
$\Prr=\FAW{\lambda_\R}=\FAW{\lambda,1}$ and denote by $\prr$ its
free quasi-free state. Adjoining a one-dimensional trivial summand to
$\lambda_\R$ amounts to adjoining a single semicircular element
freely. Thus, writing $A=L^\infty([0,1])$ with its usual trace $\tau$,
we have:
\[
   (M,\ph)=(\Prr,\prr)*(A,\tau)
   \;\; \text{where} \;\; M\cong\FAW{\lambda+\delta_0,1}.
\]
By \cite[Corollary~C]{HSV19}, every faithful normal state on either
factor has an amenable centralizer. Since $\lambda_\R$ is mixing,
$\Prr^{\prr}=\C1$, whereas $A\subset M^\ph$. So there is no
state-preserving isomorphism between the two factors. Just before
\cite[Proposition~7.5]{HSV19}, Houdayer, Shlyakhtenko and Vaes
asked whether they are isomorphic as von Neumann algebras. We answer
this question in the affirmative.

\begin{proposition}\label{prop:hsv}
If $\lambda$ is Lebesgue measure on $\R$ and $\delta_0$ is the Dirac
measure at $0$, then we have:
\[
                 \FAW{\lambda,1}\cong\FAW{\lambda+\delta_0,1},
\]
where $1$ denotes the constant multiplicity function.
\end{proposition}

Let us explain how Proposition~\ref{prop:hsv} is related to the
uniqueness of trace-scaling flows. We denote by $\core(N)$ the
continuous core of a von Neumann algebra $N$ and write
$L\F=L(\F_\infty)$ for the free group factor (see \cite{OAI26}).
By \cite[Theorem~4.8]{Shl98} and \cite[Proposition~7.5]{HSV19},
respectively, we have:
\[
       \core(\Prr)\cong L\F\ot\B(\ell^2(\N))\cong\core(M).
\]
The dual action on $\core(\Prr)$ is precisely the trace-scaling flow
constructed by R\u{a}dulescu in \cite{Rad92} (see also
\cite[Example~2.1(3)]{CN26}). Here and throughout the article, a
trace-scaling flow $\theta$ is normalized by
$\tr\circ\theta_t=e^{-t}\tr$ for all $t\in\R$. It remains open
whether R\u{a}dulescu's flow is the unique continuous trace-scaling
flow on the stabilized free group factor, up to conjugacy. By
Connes--Takesaki duality \cite{CT77,Tak03}, this amounts to asking
whether every type $\III$ factor with this continuous core is
isomorphic to $\Prr$.

In joint work with Sergiu Novac \cite[Lemma~5.2 and Theorem~E]{CN26},
we used \cite[Corollary~B]{HSV19} to distinguish the factors
$\FAW{\lambda+\delta_a+\delta_{-a},1}$, $a>0$, by the subgroups
$a\mathbb Z$ generated by the atoms of their spectral measures.
They all have continuous core
$((L\F\ot A)*L\F)\ot\B(\ell^2(\N))$. This gave an example of a full
prime factor admitting a continuum of pairwise non-cocycle-conjugate
trace-scaling flows. Our main result answers the uniqueness question
for $L\F\ot\B(\ell^2(\N))$ in the case where the crossed product is
a free Araki--Woods factor.

Given an orthogonal representation $U\colon\R\curvearrowright K_\R$,
write $K_\R=K_a\oplus K_s$ and $U=U_a\oplus U_s$ for its decomposition
into the absolutely continuous and singular parts with respect to
Lebesgue measure.

\begin{theorem}\label{thm:main}
Let $U\colon\R\curvearrowright K_\R$ be an orthogonal representation
and suppose that $N=\FAW{U}$ is a factor. Then the following are
equivalent.
\begin{enumerate}
\item[\normalfont (1)] $\core(N)\cong L\F\ot\B(\ell^2(\N))$.
\item[\normalfont (2)] $K_a\ne\{0\}$ and $\dim_\R K_s\leq 1$.
\item[\normalfont (3)] $N\cong\Prr$.
\end{enumerate}
In particular, any two continuous trace-scaling flows on
$L\F\ot\B(\ell^2(\N))$ whose crossed products are free
Araki--Woods factors are conjugate.
\end{theorem}

Let us briefly explain the main idea of the proof. The implication
$(1)\Rightarrow(2)$ follows from \cite[Proposition~6.1(c)]{HJKN24},
while $(3)\Rightarrow(1)$ follows immediately from Shlyakhtenko's
computation of the continuous core of $\Prr$ in
\cite[Theorem~4.8]{Shl98}. The difficult part is to prove $(2)\Rightarrow(3)$.
We first show in Lemma~\ref{lem:ac} that every nonzero absolutely continuous
representation of $\R$ gives rise to $(\Prr,\prr)$ up to a state-preserving
isomorphism. Since any one-dimensional orthogonal representation of
$\R$ is trivial, we are thus left with proving
Proposition~\ref{prop:hsv}.

Let $P=\Prr$, so that $M=P*A$; the main difficulty in proving
that $M\cong P$ is that the isomorphism cannot preserve the free
quasi-free states. The idea is to use a variant of the approximation argument of OpenAI
\cite[Section~5, in particular Proposition~5.1]{OAI26}, explicitly appearing in
Shlyakhtenko \cite[Proposition~1.1]{Shl26} directly on the standard form $L^2(M,\ph)$.
Indeed, by Lemma~\ref{lem:approx}, it suffices to find unitaries normalizing
$M$ which bring finitely many prescribed vectors in $L^2(M,\ph)$
arbitrarily close to $L^2(P)$ and at the same time almost fix
finitely many prescribed vectors in $L^2(P)$.

To see how to do this, write $P$ as a free product of countably many
copies of itself. We can approximate our vectors by linear combinations
of words involving only the first $k$ copies and the projections of
a finite partition of $[0,1]$. Using the homogeneity theorem of Connes and St{\o}rmer
\cite{CS78}, we conjugate these projections into the free product of
the remaining copies by a unitary which almost commutes with the free
product state. The difficulty is that this conjugation also moves the
first $k$ copies of $P$. This is where the lifting Lemma~\ref{lem:lift} comes in to correct
the effect on these copies while keeping the images of the
projections fixed.

\medskip
\noindent\textbf{Use of AI.} This article is heavily AI-assisted. Over the past few months, I have
had numerous conversations with ChatGPT Sol 6.2, and later with
ChatGPT Astra 6, 6.2 and 6.3, on the uniqueness problem for
R\u{a}dulescu's trace-scaling flow on $L\F\ot\B(\ell^2(\N))$.
My interest in this question stems from an earlier work \cite{CN26}
with Sergiu Novac (which was written without any use of LLMs).
We tried to solve this problem in \cite{CN26}, but the best we could
do was to settle a variant of it \cite[Theorem~E]{CN26}. It was
while writing \cite{CN26} that I came across the question of
Houdayer, Shlyakhtenko and Vaes answered in
Proposition~\ref{prop:hsv} and realised how it was related to the
uniqueness problem when the crossed product is a free Araki--Woods
factor.

Amidst the many discussions around the solution of the free group
factor problem during the IHP trimester in Paris, I came across the
approximation properties that appear implicitly in \cite{OAI26} and
were carefully extracted in \cite[Proposition~1.1]{Shl26}. I asked
ChatGPT Astra 6.2 if some variant of these approximation properties
could help solve our problem. After a few weeks of back and forth,
Astra 6.3 came up with a beautiful strategy for proving
Proposition~\ref{prop:hsv} by combining the approximation argument
(see Section~\ref{subsec:approx}) with the lifting Lemma~\ref{lem:lift} and the
homogeneity theorem of Connes and St{\o}rmer \cite{CS78}. The rest
of my contribution was the bookkeeping: restructuring the proof so
as to bring out the important steps, making several arguments more
precise and rewriting parts of the proof to make them easier to
follow. I take full responsibility for the correctness of the
mathematical content of this paper.

\medskip
\noindent\textbf{Acknowledgements.} I am supported by the ERC
Advanced Grant 101141693 entitled \textit{Noncommutative ergodic
theory of higher rank lattices}. I would like to thank the Institut
Henri Poincar\'e for hosting the IHP trimester on Operator Algebras in
the autumn of 2026 and all the participants for a great trimester
and many amazing mathematical discussions.

\medskip
\noindent\textbf{Convention.}
All von Neumann algebras in this article have separable predual.
All states are faithful and normal, and all orthogonal representations
are strongly continuous and act on separable real Hilbert spaces.
We take scalar products to be linear in the first variable.

\section{Preliminaries}

\subsection{Free Araki--Woods factors}\label{subsec:faw}

We recall Shlyakhtenko's construction of the free Araki--Woods von
Neumann algebras \cite{Shl97} (see also \cite[Section~2.2]{CN26}).
Given a complex Hilbert space $K$, we denote by $\mathcal F(K)$ the
full Fock space over $K$ with vacuum vector $\Om$. Thus:
\[
        \mathcal F(K)=\C\Om\oplus\bigoplus_{n\geq1}K^{\otimes n}.
\]
To each $\xi\in K$ we associate the left creation operator $\ell(\xi)$
on $\mathcal F(K)$ given by:
\[
  \ell(\xi)\Om=\xi \;\; \text{and} \;\;
  \ell(\xi)\eta=\xi\otimes\eta
  \;\; \text{for all } \eta\in K^{\otimes n} \text{ and } n\geq1.
\]
Thus $\ell(\xi)^*\ell(\eta)=\langle\eta,\xi\rangle1$ for all
$\xi,\eta\in K$. We put $s(\xi)=\ell(\xi)+\ell(\xi)^*$.

Now let $U\colon\R\curvearrowright K_\R$ be an orthogonal
representation. Denote by $K$ the complexification of $K_\R$ and by
$I$ the canonical conjugation on $K$. We still denote by $U$ the
complexification of $U$. By Stone's theorem there is a nonsingular
positive self-adjoint operator $D$ on $K$ such that $U_t=D^{\ii t}$
for all $t\in\R$. Since $I$ commutes with $U_t$, we have
$IDI=D^{-1}$. With the convention of \cite[Section~2]{HSV19}, we put:
\[
       j=\left(\frac{2}{1+D}\right)^{1/2}
       \;\; \text{and} \;\; K_0=j(K_\R).
\]
Notice that $j$ is injective and has dense range. Thus
$K_0\cap\ii K_0=\{0\}$ and $K_0+\ii K_0$ is dense in $K$.
The free Araki--Woods von Neumann algebra associated with $U$ is
given by:
\[
          \FAW{U}=\{s(\xi)\mid\xi\in K_0\}''\subset\B(\mathcal F(K)).
\]
The state $\ph_U(x)=\langle x\Om,\Om\rangle$ is called the free
quasi-free state.

Let us recall the modular data of $\ph_U$, as we will need them in
the next subsection. With our convention, the operator denoted by
$A$ in \cite{Shl97} is $D^{-1}$, since we use $U_{-t}$ in place
of Shlyakhtenko's $U_t$. Notice that $j(K)=\operatorname{dom}(D^{1/2})$
and $ID^{1/2}j(\xi)=j(\xi)$ for all $\xi\in K_\R$. Thus the
restriction of the Tomita operator to the one-particle space $K$
is $ID^{1/2}$. By \cite[(5) and (6)]{Shl97}, we have:
\[
 \begin{aligned}
 J_{\ph_U}(\xi_1\otimes\cdots\otimes\xi_n)
     &=I\xi_n\otimes\cdots\otimes I\xi_1 \;\; \text{and}\\
 \Delta_{\ph_U}^{\ii t}(\xi_1\otimes\cdots\otimes\xi_n)
     &=U_t\xi_1\otimes\cdots\otimes U_t\xi_n
 \end{aligned}
\]
for all $\xi_1,\ldots,\xi_n\in K$, $n\geq1$ and $t\in\R$.
In particular:
\[
          \sigma_t^{\ph_U}(s(\xi))=s(U_t\xi)
                 \;\; \text{for all } \xi\in K_0 \text{ and } t\in\R.
\]

By the spectral theorem, we can write:
\[
 K=\int_\R^\oplus\C^{m(x)}\,d\mu(x)
     \;\; \text{and} \;\; (U_t\xi)(x)=e^{\ii tx}\xi(x)
     \;\; \text{for all } t\in\R,
\]
where $\mu$ is a symmetric $\sigma$-finite Borel measure on $\R$ and
$m\colon\R\to\{1,2,\ldots,\infty\}$ is a symmetric Borel multiplicity
function. Here $\C^\infty$ stands for $\ell^2(\N)$. We may choose
this decomposition so that $(I\xi)(x)=\overline{\xi(-x)}$ almost
everywhere. Conversely, given such a pair $(\mu,m)$, we recover the
orthogonal representation by restricting the above unitaries to the
real Hilbert space of functions satisfying
$\xi(-x)=\overline{\xi(x)}$ almost everywhere. We also write
$(\FAW{\mu,m},\ph_{\mu,m})$ for $(\FAW{U},\ph_U)$.

Recall that $U$ is mixing if $\langle U_t\xi,\eta\rangle\to0$ as
$|t|\to\infty$ for all $\xi,\eta\in K_\R$. In that case every tensor
power $U^{\otimes n}$, $n\geq1$, is mixing, as one sees by first
considering elementary tensors. It follows from the above formula
for $\Delta_{\ph_U}^{\ii t}$ that its only invariant vectors are the
scalar multiples of $\Om$. Thus $(\FAW{U})^{\ph_U}=\C1$, since
$x\Om$ is invariant for every $x$ in the centralizer and $\Om$ is
separating.

\subsubsection*{Examples}
\begin{enumerate}
\item If $U$ is trivial and $\dim_\R K_\R=n\geq1$, then $\ph_U$ is a trace
and $\FAW{U}\cong L(\F_n)$. In particular, $\FAW{\delta_0,1}$ is
generated by one semicircular element.
\item The representation $U$ is almost periodic precisely when
$\mu$ is purely atomic. For instance, given $0<q<1$, put
$a=|\log q|$. Then $T_q=\FAW{\delta_a+\delta_{-a},1}$ is a factor
of type $\mathrm{III}_q$. The modular group of its free quasi-free
state has period $2\pi/a$ and the discrete core of $T_q$ is isomorphic to
$L\F\ot\B(\ell^2(\N))$ by \cite[Corollary~6.8]{Shl97}.
\item For the left regular representation $\lambda_\R$ on
$L^2(\R,\R)$, the Fourier transform gives Lebesgue measure with
multiplicity one. Thus $\Prr=\FAW{\lambda,1}$ and, since
$\lambda_\R$ is mixing, $\Prr^{\prr}=\C1$. The factor $\Prr$ is of
type $\III$ and its continuous core is isomorphic to
$L\F\ot\B(\ell^2(\N))$. Under this identification the
dual action agrees with the trace-scaling flow of R\u{a}dulescu
\cite{Rad92} (see \cite[Theorem~3.3 and the discussion following it]{Vae05}).
\end{enumerate}

\subsection{Sketch of the proof}
\label{sketch}

Since the proof is AI-assisted and quite technical, we give a clear roadmap to the proof highlighting the important steps and the reasons for those steps to make the proof more accessible to the reader.   

\medskip

\noindent\textbf{Step 1.}
By Lemma~\ref{lem:ac} below and Shlyakhtenko's free product
formula \cite[Theorem~2.11]{Shl97}, we can write $\Prr$ as a
free product of countably many copies of itself in a
state-preserving way. Thus, putting:
\[
 (P,\ph_P)=\mathop{*}_{j\geq1}(\Prr,\prr)_j
 \;\; \text{and} \;\;
 (M,\ph)=(P,\ph_P)*(A,\tau),
\]
where $A=L^\infty([0,1])$ with its usual trace $\tau$, we have:
\[
 P\cong\Gamma(\lambda,1)''
 \;\; \text{and} \;\;
 M\cong\Gamma(\lambda+\delta_0,1)''.
\]
Thus Proposition~\ref{prop:hsv} amounts to proving that $M\cong P$.
The advantage of writing $P$ in this way will become clear
in Step 3.

\medskip

\noindent\textbf{Step 2.}
We now use a variation of the approximation argument of OpenAI
\cite{OAI26} and
Shlyakhtenko \cite[Proposition~1.1]{Shl26}. Write:
\[
 P_k=\mathop{*}_{1\leq j\leq k}(\Prr,\prr)_j
 \;\; \text{and} \;\;
 Q_k=\mathop{*}_{j>k}(\Prr,\prr)_j
\]
and denote by $A_k$ the subalgebra of $A$ generated by the
dyadic partition of $[0,1]$ into $2^k$ intervals.

By Lemma~\ref{lem:approx}, to prove that $M\cong P$ it suffices
to construct, for every
fixed $k$, a sequence of unitaries $V_n$ normalizing $M$ on
$L^2(M,\ph)$ such that:
\begin{align*}
 \|V_n\xi-\xi\|&\longrightarrow0
    &&\text{for all } \xi\in L^2(P_k) \;\; \text{and}\\
 \dist(V_n\eta,L^2(P))&\longrightarrow0
    &&\text{for all } \eta\in L^2(P_k*A_k).
\end{align*}
Indeed, as $k$ goes to infinity, the unions of the two spaces
appearing on the right hand side are dense in $L^2(P)$ and
$L^2(M)$, respectively. The point of formulating this
approximation argument directly on $L^2(M,\ph)$ is that we
can dispense with the assumption that the automorphisms
involved preserve $\ph$.

\medskip

\noindent\textbf{Step 3.}
Fix $k$ and put $B=Q_k*A$ and $\psi=\ph|_B$. Notice that we
still have infinitely many free components at our disposal
in $Q_k$. We shall use these to conjugate $A_k$ into $P$.
More precisely, using the homogeneity theorem of Connes and
St{\o}rmer \cite{CS78} and an argument of Marrakchi and Vaes
\cite[proof of Lemma~2.3]{MV24}, we show in
Lemma~\ref{lem:part} that there exists a sequence of unitaries
$w_n\in B$ such that:
\[
 w_nA_kw_n^*\subset Q_k
 \;\; \text{and} \;\;
 \|w_n\Om_\psi-\Om_\psi w_n\|\longrightarrow0.
\]
Thus conjugation by $w_n$ sends $A_k$ into $P$ and almost
preserves the free product state. The difficulty is that it
also sends $P_k$ to $w_nP_kw_n^*$, whereas we would like to
keep $P_k$ almost fixed.

\medskip

\noindent\textbf{Step 4.}
This is where we use the bimodule construction of
Subsection~\ref{subsec:lift} and the lifting Lemma~\ref{lem:lift}.
The main idea is to construct another automorphism of $M$
which fixes $B$ pointwise and approximately undoes the effect
of conjugation by $w_n$ on $P_k$. 

Indeed, notice that $M=B*P_k$, where $P_k$ is the free
Araki--Woods factor associated with $k$ copies of the left
regular representation of $\R$. Putting $H=L^2(B,\psi)$ and
$K=L^2(\R,\C^k)$, we shall see in Subsection~\ref{subsec:lift} that:
\[
 L^2(M,\ph)=\bigoplus_{m\geq0}H\otimes(K\otimes H)^{\otimes m}.
\]
In Lemma~\ref{lem:lift}, we show that in order to construct a
state-preserving automorphism of $M$ fixing $B$ pointwise, it
suffices to construct a $B$-$B$-bimodular unitary on
$H\otimes K\otimes H$ satisfying certain compatibility
conditions with the modular operators.

Identifying this space with $L^2(\R,H\otimes\C^k\otimes H)$,
we choose the unitary which acts at $s\in\R$ by:
\[
 \xi\otimes\eta\otimes\zeta
 \longmapsto
 \xi\sigma_s^\psi(w_n)^*\otimes\eta\otimes
 \sigma_s^\psi(w_n)\zeta.
\]
The reason for introducing the modular translates of $w_n$
is precisely to ensure that the above compatibility conditions
are satisfied. Denote by $W_n$ the unitary on $L^2(M,\ph)$
obtained by applying Lemma~\ref{lem:lift}.

\medskip

\noindent\textbf{Step 5.}
We now combine Steps 3 and 4 and put:
\[
 V_n=w_nJ_\ph w_nJ_\ph W_n.
\]
Let us briefly explain why this works. Roughly speaking, on
each copy of $H$ in the above decomposition of $L^2(M,\ph)$,
the resulting unitary acts by:
\[
 b\Om_\psi\longmapsto
 \sigma_s^\psi(w_n)b\Om_\psi\sigma_t^\psi(w_n)^*
\]
for suitable $s,t\in\R$. Now the fact that $w_n$ almost
commutes with $\Om_\psi$ implies that for all fixed $s,t\in\R$
and $b\in A_k$, we have:
\[
 \|\sigma_s^\psi(w_n)b\Om_\psi\sigma_t^\psi(w_n)^*
       -w_nbw_n^*\Om_\psi\|\longrightarrow0.
\]

For vectors in $L^2(P_k)$, all the copies of $H$ in the above
decomposition are replaced by $\C\Om_\psi$. Thus, taking $b=1$
in the above equation, we see why these vectors are almost
fixed. On the other hand, for vectors in $L^2(P_k*A_k)$, the
copies of $H$ are replaced by $A_k\Om_\psi$. Since
$w_nA_kw_n^*\subset Q_k$, these vectors are asymptotically
moved into $L^2(P_k*Q_k)=L^2(P)$. This gives precisely the
two conditions required in Step 2.

\section{The three main ingredients}

\subsection{Bimodules and a lifting lemma}
\label{subsec:lift}
Let $B$ be a von Neumann algebra with a faithful normal state $\psi$
and let $U\colon\R\curvearrowright K_\R$ be an orthogonal
representation. Consider the free product:
\[
                  (M,\ph)=(B,\psi)*(\FAW{U},\ph_U).
\]
In the proof of Theorem~\ref{thm:main} we shall replace $U$ by
another orthogonal representation, keeping the first free component
$B$ fixed. Let us explain how to do this. We first describe
$L^2(M,\ph)$ as a $B$-$B$-bimodule.

Let $H=L^2(B,\psi)$ and denote by $\Om$ the canonical vector
associated with $\psi$. We view $H$ as a subspace of $L^2(M,\ph)$,
so that $\Om$ is also the canonical vector associated with $\ph$.
As before, denote by $K$ the complexification of $K_\R$. We claim
that:
\begin{equation}\label{eq:grading}
 L^2(M,\ph)=\bigoplus_{n\geq0}\HH_n
 \;\; \text{where} \;\;
 \HH_n=H\otimes(K\otimes H)^{\otimes n}
 \;\; \text{for all } n\geq0.
\end{equation}
To see this, put $H^\circ=H\ominus\C\Om$. Recall that
$L^2(M,\ph)\ominus\C\Om$ is the direct sum of the alternating tensor
products of $H^\circ$ and
$\mathcal F(K)\ominus\C\Om=\bigoplus_{r\geq1}K^{\otimes r}$.
We group these summands according to the total number of copies of
$K$ occurring in them.

Let us first see what happens for $n=0,1,2$. If there is no
occurrence of $K$, we get $\HH_0=\C\Om\oplus H^\circ=H$.
If there is exactly one copy of $K$, the possible summands are
$K$, $H^\circ\otimes K$, $K\otimes H^\circ$ and
$H^\circ\otimes K\otimes H^\circ$. Taking their direct sum, we get:
\[
   \HH_1=(\C\Om\oplus H^\circ)\otimes K\otimes(\C\Om\oplus H^\circ)
        =H\otimes K\otimes H.
\]
If there are two copies of $K$, they can either occur in the same
tensor power $K^{\otimes2}$ or be separated by a copy of $H^\circ$.
Allowing also for a copy of $H^\circ$ at either end, we get:
\begin{align*}
 \HH_2
   &=H\otimes\big(K^{\otimes2}\oplus(K\otimes H^\circ\otimes K)\big)
        \otimes H\\
   &=H\otimes K\otimes(\C\Om\oplus H^\circ)\otimes K\otimes H\\
   &=H\otimes K\otimes H\otimes K\otimes H.
\end{align*}
In general, there are $n+1$ places where a copy of $H^\circ$ may
occur, namely before the first copy of $K$, between two consecutive
copies of $K$ and after the last one. At each of these places we
insert $\Om$ if there is no letter from $B$. Conversely, expanding
each copy of $H$ as $\C\Om\oplus H^\circ$ in
$H\otimes(K\otimes H)^{\otimes n}$, we recover each of the above
summands with $n$ copies of $K$ exactly once. This proves
\eqref{eq:grading}.

The advantage of writing $L^2(M,\ph)$ in this way is that the two
actions of $B$ are now easy to describe. Denote by $L$ and $R$ the
left and right actions of $B$ on $H$. Thus:
\[
   L(b)h=bh \;\; \text{and} \;\; R(b)h=hb=J_\psi b^*J_\psi h
      \;\; \text{for all } b\in B \text{ and } h\in H.
\]
On $\HH_n$, the left action of $B$ is given by $L$ on the first
copy of $H$ and the right action by $R$ on the last copy of $H$.
For $n=0$ these are the two actions on the same copy of $H$.

In order to recover $M$ from this description, we also need to know
how the generators $s(\xi)$ of the second free component act. For
$\xi\in K_0$, define $\ell_B(\xi)$ and $r_B(\xi)$ on $L^2(M,\ph)$
as follows:
\[
 \ell_B(\xi)\zeta=\Om\otimes\xi\otimes\zeta
   \;\; \text{and} \;\;
 r_B(\xi)\zeta=\zeta\otimes I\xi\otimes\Om
\]
for all $\zeta\in\HH_n$ and $n\geq0$. We claim that:
\begin{equation}\label{eq:two-actions}
 s(\xi)\zeta=(\ell_B(\xi)+\ell_B(\xi)^*)\zeta
   \;\; \text{and} \;\;
 \zeta s(\xi)=(r_B(\xi)+r_B(\xi)^*)\zeta
\end{equation}
for all $\zeta\in L^2(M,\ph)$.

Indeed, for $h\in H$ we have $s(\xi)h=\Om\otimes\xi\otimes h$.
For $n\geq1$, consider a vector
$h\otimes\eta\otimes\zeta\in H\otimes K\otimes\HH_{n-1}=\HH_n$.
If $h\in H^\circ$, the word begins with a letter from $B$, so
$s(\xi)$ only adds a letter on the left. If $h=\Om$, the word begins
with $\eta$ and we also get the term $\ell(\xi)^*\eta$ in the Fock
space. Writing $h=\langle h,\Om\rangle\Om+h^\circ$, we thus get:
\begin{align*}
 s(\xi)(h\otimes\eta\otimes\zeta)
   &=\Om\otimes\xi\otimes h\otimes\eta\otimes\zeta
      +\langle h,\Om\rangle\langle\eta,\xi\rangle\zeta\\
   &=(\ell_B(\xi)+\ell_B(\xi)^*)(h\otimes\eta\otimes\zeta).
\end{align*}
For the right action, recall that the modular conjugation of a free
product reverses the order of a reduced word and applies the modular
conjugation of each free component to the corresponding letter.
Thus, by Section~\ref{subsec:faw}, $J_\ph$ reverses the order of
the tensor factors in $\HH_n$ and applies $J_\psi$ to each copy of
$H$ and $I$ to each copy of $K$. In particular:
\[
 J_\ph\ell_B(\xi)J_\ph\zeta
  =J_\ph(\Om\otimes\xi\otimes J_\ph\zeta)
  =\zeta\otimes I\xi\otimes\Om=r_B(\xi)\zeta.
\]
Since $s(\xi)$ is self-adjoint, its right action is given by
$J_\ph s(\xi)J_\ph$. This proves the second equality in
\eqref{eq:two-actions}.

Since the modular automorphism group of $\ph$ restricts to the
modular automorphism group of each free component, $\Delta_\ph^{\ii t}$
acts by $\Delta_\psi^{\ii t}$ on each copy of $H$ and by $U_t$ on
each copy of $K$. We shall use the following notation.

\begin{definition}
Denote by $\mathcal J$ and $\mathcal D^{\ii t}$ the restrictions of
$J_\ph$ and $\Delta_\ph^{\ii t}$ to $\HH_1=H\otimes K\otimes H$,
respectively. Thus:
\begin{equation}\label{eq:modular-one}
 \begin{aligned}
  \mathcal J(h\otimes\xi\otimes k)&=J_\psi k\otimes I\xi\otimes J_\psi h
                                   \;\; \text{and}\\
  \mathcal D^{\ii t}&=\Delta_\psi^{\ii t}\otimes U_t\otimes\Delta_\psi^{\ii t}
 \end{aligned}
\end{equation}
for all $h,k\in H$, $\xi\in K$ and $t\in\R$.
\end{definition}

Suppose now that we are given two orthogonal representations $U_1$
and $U_2$. If $U_1$ and $U_2$ are orthogonally equivalent, we clearly
get a state-preserving isomorphism of the two free products fixing
$B$ pointwise. The point of the following lemma is that it suffices
to have a unitary between the two spaces of words containing a
single copy of $K_i$, provided it intertwines the two actions of
$B$ and the operators in \eqref{eq:modular-one}.

\begin{lemma}\label{lem:lift}
For $i=1,2$, let $(M_i,\ph_i)=(B,\psi)*(\FAW{U_i},\ph_{U_i})$.
Denote by $K_i$ the complexification of the real Hilbert space
of $U_i$ and by $I_i$ its canonical conjugation. Suppose that
there exists a $B$-$B$-bimodular unitary
$V\colon H\otimes K_1\otimes H\to H\otimes K_2\otimes H$
intertwining the operators in \eqref{eq:modular-one} in the following sense:
\[
        V\mathcal J_1=\mathcal J_2V
        \;\; \text{and} \;\;
        V\mathcal D_1^{\ii t}=\mathcal D_2^{\ii t}V
        \;\; \text{for all } t\in\R.
\]
Then $V$ extends to a unitary $W\colon L^2(M_1,\ph_1)\to L^2(M_2,\ph_2)$
such that $W|_H=\id_H$ and $WM_1W^*=M_2$. Moreover,
$x\mapsto WxW^*$ preserves the states and fixes $B$ pointwise.
\end{lemma}

\begin{proof}
Denote by $\HH_n^{(i)}$ the $n$-th summand of $L^2(M_i,\ph_i)$ in
\eqref{eq:grading}. We shall construct a unitary
$W_n\colon\HH_n^{(1)}\to\HH_n^{(2)}$ for every $n\geq0$. We give
the details here since we will need the explicit form of $W$ in
the proof of Proposition~\ref{prop:hsv}.

Put $W_0=\id_H$ and $W_1=V$. Let us first explain how to define
$W_2$. On $H\otimes K_1\otimes H\otimes K_1\otimes H$, we want
to apply $V$ twice, once to the first three tensor factors and
once to the last three. As the two triples have a copy of $H$ in
common, we need to check that the order in which we apply $V$ does
not matter. More precisely, we claim that:
\[
 (1_{H\otimes K_2}\otimes V)(V\otimes1_{K_1\otimes H})
   =(V\otimes1_{K_2\otimes H})(1_{H\otimes K_1}\otimes V).
\]
To see this, put $\widetilde K=K_1\oplus K_2$ and extend $V$ to
an operator $\widetilde V$ on $H\otimes\widetilde K\otimes H$ by
putting it equal to zero on $H\otimes K_2\otimes H$. Denote by
$L(B)$ and $R(B)$ the images of $B$ under its left and right
actions on $H=L^2(B,\psi)$. By bimodularity, $\widetilde V$
commutes with $L(b)\otimes1\otimes1$ and $1\otimes1\otimes R(b)$
for all $b\in B$. Since $L(B)'=R(B)$ and $R(B)'=L(B)$, we get:
\[
        \widetilde V\in R(B)\ot\B(\widetilde K)\ot L(B).
\]
On $H\otimes\widetilde K\otimes H\otimes\widetilde K\otimes H$,
consider the operators:
\[
 V_{123}=\widetilde V\otimes1\otimes1
 \;\; \text{and} \;\; V_{345}=1\otimes1\otimes\widetilde V.
\]
By the above inclusion, $V_{123}$ and $V_{345}$ belong to the weakly
closed linear spans of the operators of the following forms,
respectively:
\[
 \begin{aligned}
   &R(a)\otimes S\otimes L(b)\otimes1\otimes1 \;\; \text{and}\\
   &1\otimes1\otimes R(c)\otimes T\otimes L(d)
 \end{aligned}
\]
with $a,b,c,d\in B$ and $S,T\in\B(\widetilde K)$. The only tensor
factor on which both operators can act nontrivially is the third
one. On this copy of $H$, the first operator acts by $L(b)$ and
the second by $R(c)$. These commute since $b(hc)=(bh)c$ for all
$h\in H$. As commutants are weakly closed, $V_{123}$ and $V_{345}$
commute as well. Restricting their product to $\HH_2^{(1)}$ proves
the claim and gives the desired unitary $W_2$.

In general, we apply $V$ to each copy of $K_1$ together with the
two copies of $H$ adjacent to it. Two consecutive applications
commute by the above argument and nonconsecutive ones act on
disjoint tensor factors. We thus get a well-defined unitary
$W_n\colon\HH_n^{(1)}\to\HH_n^{(2)}$. Put
$W=\bigoplus_{n\geq0}W_n$. By construction $W$ intertwines both
actions of $B$ and $W\Om=\Om$. Applying the same construction to
$V^*$ gives $W^*$. It therefore suffices to show that
$WM_1W^*\subset M_2$.

Write $s_i(\xi)$ for the generators of the $i$-th free Araki--Woods
algebra and $K_{i,0}$ for the corresponding real subspace of $K_i$.
Fix $\xi\in K_{1,0}$ and put $\widetilde\ell=W\ell_B(\xi)W^*$,
where $\ell_B(\xi)$ is the left creation operator for $M_1$.
By \eqref{eq:two-actions}, $Ws_1(\xi)W^*=\widetilde\ell+\widetilde\ell^*$.
In defining $W_{n+1}$, we may first apply $W_n$ to the last $2n+1$
tensor factors and then $V$ to the first three. Hence, for all
$h\in H$ and $\zeta\in(K_2\otimes H)^{\otimes n}$, we have:
\begin{equation}\label{eq:transport-creation}
 \begin{aligned}
 \widetilde\ell(h\otimes\zeta)
   &=W_{n+1}\big(\Om\otimes\xi\otimes W_n^*(h\otimes\zeta)\big)\\
   &=V(\Om\otimes\xi\otimes h)\otimes\zeta.
 \end{aligned}
\end{equation}
Thus $\widetilde\ell$ replaces the first copy of $H$ by
$H\otimes K_2\otimes H$ and leaves the remaining tensor factors
unchanged. Its adjoint acts on the first three tensor factors and
vanishes on $H$.

Since $M_2'=J_{\ph_2}M_2J_{\ph_2}$, it suffices to check that
$\widetilde\ell+\widetilde\ell^*$ commutes with the right actions
of $B$ and of $s_2(\eta)$ for all $\eta\in K_{2,0}$. The first
assertion follows from the right $B$-linearity of $W$ and the fact
that $s_1(\xi)$ commutes with the right action of $B$. Fix
$\eta\in K_{2,0}$ and put $r=r_B(\eta)$ for $M_2$. By
\eqref{eq:two-actions}, the right action of $s_2(\eta)$ is $r+r^*$.

Since $r$ adds $I_2\eta\otimes\Om$ on the right,
\eqref{eq:transport-creation} gives $\widetilde\ell r=r\widetilde\ell$
and hence $\widetilde\ell^*r^*=r^*\widetilde\ell^*$. On
$\HH_n^{(2)}$ with $n\geq1$, $r^*$ takes the scalar product of the
last two tensor factors with $I_2\eta\otimes\Om$. Hence
$r^*\widetilde\ell=\widetilde\ell r^*$ on these summands. Similarly,
$\widetilde\ell^*r=r\widetilde\ell^*$ there. On $H$, both $r^*$ and
$\widetilde\ell^*$ vanish. Expanding the two products on $H$, we
are therefore left with proving that:
\begin{equation}\label{eq:vacuum}
          r^*\widetilde\ell h=\widetilde\ell^*r h
          \;\; \text{for all } h\in H.
\end{equation}

It is precisely here that we use the fact that $V$ intertwines
both operators in \eqref{eq:modular-one}. Let
$S_i=J_{\ph_i}\Delta_{\ph_i}^{1/2}$ be the Tomita operator of
$(M_i,\ph_i)$. By the spectral theorem, $V$ maps
$\HH_1^{(1)}\cap\operatorname{dom}(S_1)$ onto
$\HH_1^{(2)}\cap\operatorname{dom}(S_2)$ and $S_2V=VS_1$ on the
former space. Since $s_1(\xi)$ is self-adjoint and
$s_1(\xi)\Om=\Om\otimes\xi\otimes\Om$, we get:
\[
  \zeta_0:=\widetilde\ell\Om=V(s_1(\xi)\Om)\in\operatorname{dom}(S_2)
     \;\; \text{and} \;\; S_2\zeta_0=\zeta_0.
\]
Recall that $S_2^*$ is the Tomita operator of $M_2'$ with respect
to $\Om$. In particular $S_2^*(\Om x)=\Om x^*$ for all $x\in M_2$.
For $b,c\in B$, we have $\widetilde\ell(\Om b)=\zeta_0 b$ by
\eqref{eq:transport-creation} and the right $B$-linearity of $V$.
Also $r(\Om c)=\Om c\,s_2(\eta)$ since $r^*$ vanishes on $H$. Hence:
\begin{align*}
 \langle\widetilde\ell(\Om b),r(\Om c)\rangle
  &=\langle\zeta_0,\Om c\,s_2(\eta)b^*\rangle\\
  &=\langle\Om b\,s_2(\eta)c^*,\zeta_0\rangle\\
  &=\langle r(\Om b),\widetilde\ell(\Om c)\rangle.
\end{align*}
In the second equality we used
$\langle S_2\zeta_0,\zeta\rangle=\langle S_2^*\zeta,\zeta_0\rangle$
with $\zeta=\Om c\,s_2(\eta)b^*$. Both sides of \eqref{eq:vacuum}
belong to $H$. Since $\Om B$ is dense in $H$, the above computation
proves \eqref{eq:vacuum}. This finishes the proof.
\end{proof}

\subsection{The absolutely continuous part}

We first deal with the case where the spectral measure of $U$ is
absolutely continuous with respect to Lebesgue measure. In this
case the isomorphism in Theorem~\ref{thm:main} can be chosen to
preserve the free quasi-free states. Recall that a von Neumann
algebra is a factor of type $\III$ if and only if its continuous
core is a factor (see \cite[Chapter~XII]{Tak03}).

\begin{lemma}\label{lem:ac}
Let $U$ be a nonzero orthogonal representation of $\R$ whose
spectral measure is absolutely continuous with respect to Lebesgue
measure. Then we have a state-preserving isomorphism:
\[
                   (\FAW{U},\ph_U)\cong(\Prr,\prr).
\]
\end{lemma}

\begin{proof}
Write $U=U_0\oplus U_1$, where both $U_0$ and $U_1$ are nonzero.
Indeed, since the spectral measure is diffuse, we can partition
the spectrum into two symmetric Borel sets of positive spectral
measure. Put:
\[
    (B,\psi)=(\FAW{U_0},\ph_{U_0})
    \;\; \text{and} \;\; U_2=\lambda_\R^{\oplus\infty}.
\]
Since the spectral measure of $U_0$ is diffuse, $B$ is a factor of
type $\III$ by \cite[Theorem~6.10]{Shl97}. We claim that there is
a state-preserving isomorphism:
\begin{equation}\label{eq:replace}
 (B,\psi)*(\FAW{U_1},\ph_{U_1})
      \cong (B,\psi)*(\FAW{U_2},\ph_{U_2})
\end{equation}
which is the identity on $B$.

To prove the claim, put $H=L^2(B,\psi)$ and
$K=L^2(\R,\ell^2(\N))$. We realize the complexification of $U_2$
on $K$ by $(U_{2,t}f)(s)=f(s-t)$, with the usual conjugation $I$
on $K$. Since the spectral measure of $U_1$ is absolutely continuous,
we may realize its complexification on an invariant subspace
$K_1\subset K$ which is also invariant under $I$. Indeed, in the
spectral decomposition of $U_2$ the multiplicity is infinite almost
everywhere. It therefore suffices to choose the embedding on the
positive half-line and to use the conjugations to define it on the
negative half-line.

By Lemma~\ref{lem:lift}, we are looking for a $B$-$B$-bimodular
unitary from $H\otimes K_1\otimes H$ onto $H\otimes K\otimes H$
intertwining $\mathcal J$ and $\mathcal D^{\ii t}$. Let $p$ be the
orthogonal projection onto $H\otimes K_1\otimes H$ and let
$\mathcal M$ be the von Neumann algebra on $H\otimes K\otimes H$
generated by $L(B)\otimes1\otimes1$, $1\otimes1\otimes R(B)$ and
the unitaries:
\[
        \mathcal D^{\ii t}=\Delta_\psi^{\ii t}\otimes U_{2,t}
                            \otimes\Delta_\psi^{\ii t}
                 \;\; \text{for all } t\in\R.
\]
Then $p\in\mathcal M'$ and $\mathcal Jp\mathcal J=p$. Extending
the desired unitary by zero on the orthogonal complement of
$p(H\otimes K\otimes H)$, we see that our claim boils down to
finding a partial isometry $v\in\mathcal M'$ such that:
\[
       v^*v=p \;\; \text{and} \;\; vv^*=1
         \;\; \text{and} \;\; \mathcal Jv\mathcal J=v.
\]

Let us first show that $\mathcal M$ is a factor of type $\III$.
Put $Q=B\ot B^{\op}$ and denote by $\sigma$ and $\rho$ the modular
automorphism groups of $\psi$ and $\psi^{\op}$, respectively.
We represent $a\otimes b^{\op}$ by $L(a)\otimes1\otimes R(b)$.
Notice that:
\[
 \rho_t(b^{\op})=\sigma_{-t}(b)^{\op}
 \;\; \text{and} \;\;
 \Delta_\psi^{\ii t}R(b)\Delta_\psi^{-\ii t}=R(\sigma_t(b))
\]
for all $b\in B$ and $t\in\R$. Thus the action of $\mathcal D^{\ii t}$
on $Q$ is given by $\alpha_t=\sigma_t\otimes\rho_{-t}$. We have:
\[
                       \mathcal M\cong Q\rtimes_\alpha\R.
\]
Indeed, identify $H\otimes K\otimes H$ with
$L^2(\R,H\otimes H\otimes\ell^2(\N))$ and conjugate by the unitary
which acts at $s\in\R$ by
$\Delta_\psi^{-\ii s}\otimes\Delta_\psi^{-\ii s}\otimes1$. Under this
conjugation, $x\in Q$ acts at $s$ by $\alpha_{-s}(x)$ and
$\mathcal D^{\ii t}$ acts by translation by $t$. This is an
amplification of the usual crossed product representation.

Since $\psi\otimes\psi^{\op}$ is $\alpha$-invariant, the modular
automorphism group of its dual weight fixes the canonical unitaries
of $\R$ in $Q\rtimes_\alpha\R$ and restricts to
$\sigma_r\otimes\rho_r$ on $Q$ (see \cite[Chapter~X]{Tak03}).
Thus the two copies of $\R$ in the iterated crossed product
commute. Their joint action on $Q$ is given by:
\[
        \beta_{(t,r)}=\sigma_{t+r}\otimes\rho_{r-t}
             \;\; \text{for all } t,r\in\R.
\]
Making the change of variables $(t,r)\mapsto(t+r,r-t)$, we get:
\begin{align*}
   \core(\mathcal M)
    &\cong Q\rtimes_\beta\R^2\\
    &\cong (B\rtimes_\sigma\R)\ot(B^{\op}\rtimes_\rho\R)
     =\core(B)\ot\core(B^{\op}).
\end{align*}
Both cores on the right hand side are factors. It follows that
$\mathcal M$ is a factor of type $\III$ and hence so is $\mathcal M'$.

Since $p\ne0$, we may now choose $v\in\mathcal M'$ with $v^*v=p$
and $vv^*=1$. It remains to arrange that $v$ commutes with
$\mathcal J$. By \eqref{eq:modular-one}, $\mathcal J$ exchanges
the left and right copies of $B$ and commutes with $\mathcal D^{\ii t}$
for all $t\in\R$. Thus $\gamma(x)=\mathcal Jx\mathcal J$ defines
a conjugate-linear $*$-automorphism of $\mathcal M'$ with
$\gamma^2=\id$ and $\gamma(p)=p$. Put $u=v^*\gamma(v)$. Then
$u$ is a unitary in $p\mathcal M'p$ and:
\[
          \gamma(u)=u^* \;\; \text{and} \;\; \gamma(v)=vu.
\]
By conjugate-linearity, $\gamma$ fixes both the real and imaginary
parts of $u$, hence also its spectral projections. Taking a Borel
square root $z$ of $u$ in $p\mathcal M'p$, we therefore have
$\gamma(z)=z^*$. It follows that:
\[
                     \gamma(vz)=vu z^*=vz.
\]
Replacing $v$ by $vz$ and restricting it to $H\otimes K_1\otimes H$
gives the unitary required in Lemma~\ref{lem:lift}. This proves
\eqref{eq:replace}.

Finally, $U_0\oplus U_2$ is orthogonally equivalent to $U_2$ by
the spectral theorem. By \eqref{eq:replace} and
\cite[Theorem~2.11]{Shl97}, we get
$(\FAW{U},\ph_U)\cong(\FAW{U_2},\ph_{U_2})$. Applying what we have
just proved to $U=\lambda_\R$ gives the result.
\end{proof}

\subsection{The main approximation argument}\label{subsec:approx}

We now turn to Proposition~\ref{prop:hsv}. Recall that
$\Prr=\FAW{\lambda,1}$ and that $(A,\tau)$ denotes $L^\infty([0,1])$
with its usual trace. Since $(A,\tau)$ is the free Araki--Woods
algebra associated with the one-dimensional trivial representation,
\cite[Theorem~2.11]{Shl97} gives:
\[
  (\FAW{\lambda+\delta_0,1},\ph_{\lambda+\delta_0,1})
       \cong(\Prr,\prr)*(A,\tau).
\]
For the proof it will be convenient to write $(\Prr,\prr)$ as a
free product of countably many copies of itself. Indeed, put
$U=\bigoplus_{j\geq1}\lambda_\R$. Applying the same result to this
direct sum and then Lemma~\ref{lem:ac}, we get:
\[
    (P,\ph_P):=\mathop{*}_{j\geq1}(\Prr,\prr)_j
                 \cong(\FAW{U},\ph_U)\cong(\Prr,\prr).
\]
Taking the free product of this state-preserving isomorphism with
the identity on $A$, we may thus write the free product $(M,\ph)$
of the introduction as follows:
\[
                   (M,\ph)=(P,\ph_P)*(A,\tau).
\]
Thus $P\cong\FAW{\lambda,1}$ and $M\cong\FAW{\lambda+\delta_0,1}$.
Proposition~\ref{prop:hsv} amounts to proving that $M\cong P$ as
von Neumann algebras.

The point of writing $P$ as an infinite free product is that we can
approximate any finite family of vectors in $L^2(P,\ph_P)$ by linear
combinations of words in the first $k$ free components, for $k$ large
enough. We will use the remaining free components to conjugate the
projections of a finite partition of $[0,1]$ into $P$. Since
$A\subset M^\ph$ and $P\cap M^\ph=P^{\ph_P}=\C1$, no $\ph$-preserving
automorphism of $M$ can send a nontrivial projection of $A$ into $P$.

We first state the approximation lemma that we will use. This is
a variation of the argument in \cite[Section~5]{OAI26}, in the form
given in \cite[Proposition~1.1]{Shl26}. The point of working on
$L^2(M,\ph)$ is that a unitary $V$ normalizing $M$ need not fix
$\Om_\ph$. In particular, the automorphism $\Ad(V)$ of $M$ need
not preserve $\ph$.

\begin{lemma}\label{lem:approx}
Put $\HH=L^2(M,\ph)$ and $\K=L^2(P,\ph_P)\subset\HH$. Suppose
that for all finite subsets $E\subset\K$ and $F\subset\HH$ and
all $\varepsilon>0$, there exists a unitary $V\in\U(\HH)$ such
that $VMV^*=M$ and:
\[
  \|V\xi-\xi\|<\varepsilon \;\; \text{for all } \xi\in E
  \;\; \text{and} \;\;
  \dist(V\eta,\K)<\varepsilon \;\; \text{for all } \eta\in F.
\]
Then $M\cong P$.
\end{lemma}

\begin{proof}
Let $\mathcal V=\{V\in\U(\HH)\mid VMV^*=M\}$. We first show that
there exists a unitary $W\colon\K\to\HH$ which is a strong limit
of restrictions of unitaries in $\mathcal V$ to $\K$.

Consider the strong operator closure $\mathcal I$ of
$\{V|_\K\mid V\in\mathcal V\}$ in the space of isometries from $\K$
to $\HH$. This space is completely metrizable. Indeed, on isometries,
strong convergence amounts to pointwise convergence on a countable
dense subset of the unit ball of $\K$, and a pointwise limit on
this subset extends uniquely to an isometry.

Choose a dense sequence $(\eta_j)_{j\geq1}$ in $\HH$. For all
$j,k\geq1$, put:
\[
       \mathcal O_{j,k}=\{W\in\mathcal I\mid
                        \dist(\eta_j,W\K)<1/k\}.
\]
This set is open since it is the union, over $\xi\in\K$, of the
open sets given by $\|\eta_j-W\xi\|<1/k$. We claim that it is
dense. By the definition of $\mathcal I$, it suffices to approximate
$U|_\K$ for every $U\in\mathcal V$. Let $E\subset\K$ be finite and
let $\varepsilon>0$. Apply the assumption to $E$, $F=\{U^*\eta_j\}$
and $\min\{\varepsilon,1/k\}$. We get $V\in\mathcal V$ such that:
\[
  \dist(\eta_j,UV^*\K)=\dist(VU^*\eta_j,\K)<1/k
\]
and:
\[
  \|UV^*\xi-U\xi\|=\|V\xi-\xi\|<\varepsilon
           \;\; \text{for all } \xi\in E.
\]
Since $UV^*\in\mathcal V$, this proves the claim.

By the Baire category theorem we can take
$W\in\bigcap_{j,k\geq1}\mathcal O_{j,k}$. Its range is closed and
contains every $\eta_j$, so $W$ is onto. Choose $U_n\in\mathcal V$
such that $U_n|_\K\to W$ strongly.

We now show that $W(P|_\K)W^*=M$. Let $x\in P$ and $\xi\in\K$.
Since $x\xi\in\K$, we have:
\begin{align*}
 \|U_nxU_n^*W\xi-Wx\xi\|
   &\leq\|x\|\,\|W\xi-U_n\xi\|+\|U_nx\xi-Wx\xi\|\\
   &\longrightarrow0.
\end{align*}
Since $W$ is onto, $U_nxU_n^*$ converges strongly to
$W(x|_\K)W^*$. The former operators belong to $M$, so
$W(P|_\K)W^*\subset M$.

Conversely, let $E_P\colon M\to P$ be the $\ph$-preserving
conditional expectation onto the first free component and let
$e_P$ be the orthogonal projection onto $\K$. Recall that
$e_Pze_P=E_P(z)e_P$ for all $z\in M$. Indeed, on $P\Om_\ph$ this
follows from $e_Pz\Om_\ph=E_P(z)\Om_\ph$ and the $P$-bimodularity
of $E_P$. Thus, for $y\in M$ and $\xi,\eta\in\K$, we have:
\begin{align*}
 \langle E_P(U_n^*yU_n)\xi,\eta\rangle
    &=\langle yU_n\xi,U_n\eta\rangle\\
    &\longrightarrow\langle yW\xi,W\eta\rangle
      =\langle W^*yW\xi,\eta\rangle.
\end{align*}
Since $P|_\K$ is weakly closed, $W^*yW\in P|_\K$. This proves the
reverse inclusion and finishes the proof.
\end{proof}

The next lemma will be applied to the projections corresponding to
a finite partition of $[0,1]$. We want to conjugate these projections
into a copy of $\Prr$ by a unitary which almost commutes with the
vector implementing the free product state.

\begin{lemma}\label{lem:part}
Let $(Q,\psi_Q)\cong(\Prr,\prr)$ and put
$(B,\psi)=(Q,\psi_Q)*(A,\tau)$. Let $p_1,\ldots,p_d\in A$ be
nonzero pairwise orthogonal projections with sum $1$. Then there
exists a sequence $(w_n)_{n\geq1}$ in $\U(B)$ such that:
\[
 w_np_jw_n^*\in Q \;\; \text{for all } 1\leq j\leq d
 \;\; \text{and} \;\;
 \|w_n\Om_\psi-\Om_\psi w_n\|\longrightarrow0.
\]
\end{lemma}

\begin{proof}
We use the argument of \cite[proof of Lemma~2.3]{MV24} for a
finite partition of unity. Put $t_j=\tau(p_j)$ for all
$1\leq j\leq d$ and fix $\varepsilon>0$.

Let us first find projections in $Q$ which play the role of the
$p_j$'s for a state close to $\psi$. Choose nonzero pairwise
orthogonal projections $q_1,\ldots,q_d$ in $Q$ with sum $1$ and
a faithful normal state $\chi_j$ on each $q_jQq_j$. Define:
\[
       \chi_Q(x)=\sum_{j=1}^d t_j\chi_j(q_jxq_j)
           \;\; \text{for all } x\in Q.
\]
Then $q_j\in Q^{\chi_Q}$ and $\chi_Q(q_j)=t_j$ for all $j$.
Since $Q$ is a type $\III$ factor, we may assume, after conjugating
$\chi_Q$ and the $q_j$'s by the same unitary in $Q$, that
$\|\chi_Q-\psi_Q\|<\varepsilon$ by \cite{CS78}. Let
$E_Q\colon B\to Q$ be the free product expectation and put
$\chi=\chi_Q\circ E_Q$. Since $\psi=\psi_Q\circ E_Q$, we have
$\|\chi-\psi\|<\varepsilon$. By $Q$-bimodularity of $E_Q$, we also
have $q_j\in B^\chi$ for all $j$.

We now apply the homogeneity theorem of Connes and St{\o}rmer
in each of the corners $q_jBq_j$. For a normal
functional $\omega$ on $B$ and $v\in B$, write
$(v\omega v^*)(x)=\omega(v^*xv)$ for all $x\in B$. Since
$B\cong\FAW{\lambda+\delta_0,1}$, its continuous core is a factor
by \cite[Proposition~7.5]{HSV19}. Hence $B$ is of type $\III$.
We can therefore choose partial isometries $u_j\in B$ with $u_j^*u_j=p_j$ and
$u_ju_j^*=q_j$. Now $\psi(p_j)=\chi(q_j)=t_j$. Thus
$t_j^{-1}u_j\psi u_j^*$ and $t_j^{-1}q_j\chi q_j$ restrict to
faithful normal states on the type $\III$ factor $q_jBq_j$.
By \cite{CS78}, there is a unitary $z_j\in q_jBq_j$ such that,
putting $v_j=z_ju_j$, we have:
\[
   \|v_j\psi v_j^*-q_j\chi q_j\|<t_j\varepsilon
                \;\; \text{for all } 1\leq j\leq d.
\]

Since $v_j^*v_j=p_j$ and $v_jv_j^*=q_j$, the sum $w=\sum_{j=1}^d v_j$
is a unitary in $B$ satisfying $wp_jw^*=q_j$ for all $j$. Moreover,
$p_j\in B^\psi$ and $q_j\in B^\chi$. Thus $\psi(p_ixp_j)=0$ and
$\chi(q_ixq_j)=0$ for all $x\in B$ and $i\ne j$. It follows that:
\[
  \|w\psi w^*-\chi\|
    \leq\sum_{j=1}^d\|v_j\psi v_j^*-q_j\chi q_j\|<\varepsilon.
\]
Finally, the vectors $w\Om_\psi w^*$ and $\Om_\psi$ in the natural
positive cone implement $w\psi w^*$ and $\psi$, respectively. By
the Powers--St{\o}rmer inequality \cite[Lemma~2.10(2)]{Haa75},
we get:
\[
  \|w\Om_\psi-\Om_\psi w\|^2
   =\|w\Om_\psi w^*-\Om_\psi\|^2
   \leq\|w\psi w^*-\psi\|<2\varepsilon.
\]
Taking $\varepsilon$ tending to zero proves the lemma.
\end{proof}

\section{End of the proof}

\begin{proof}[Proof of Proposition~\ref{prop:hsv}]
With the notation introduced at the beginning of
Section~\ref{subsec:approx}, it suffices to show that $M\cong P$.
For every $k\geq1$, put:
\[
    P_k=\mathop{*}_{1\leq j\leq k}(\Prr,\prr)_j
      \;\; \text{and} \;\;
    Q_k=\mathop{*}_{j>k}(\Prr,\prr)_j.
\]
Denote by $A_k$ the subalgebra of $A$ generated by the dyadic
partition of $[0,1]$ into $2^k$ intervals. We view all these
algebras as subalgebras of $M$ and always use the restrictions of
$\ph$ when taking free products and $L^2$-spaces. In particular,
$P_k*A_k$ denotes the von Neumann subalgebra of $M$ generated by
$P_k$ and $A_k$.

For every fixed $k$ we will construct a sequence of unitaries $V_n$
on $L^2(M,\ph)$ normalizing $M$ such that:
\begin{align}
  \lim_{n\to\infty}\|V_n\xi-\xi\|&=0
       &&\text{for all } \xi\in L^2(P_k) \;\; \text{and}\label{eq:fix}\\
  \lim_{n\to\infty}\dist(V_n\eta,L^2(P))&=0
       &&\text{for all } \eta\in L^2(P_k*A_k).\label{eq:move}
\end{align}
Let us explain why this suffices to prove that $M\cong P$.
The $P_k$'s generate $P$ and the $A_k$'s generate $A$. Hence:
\[
  \overline{\bigcup_{k\geq1}L^2(P_k)}=L^2(P)
  \;\; \text{and} \;\;
  \overline{\bigcup_{k\geq1}L^2(P_k*A_k)}=L^2(M).
\]
Given $E$, $F$ and $\varepsilon$ as in Lemma~\ref{lem:approx},
first choose $k$ large enough to approximate the vectors in $E$
and $F$ within $\varepsilon/3$ by vectors in $L^2(P_k)$ and
$L^2(P_k*A_k)$, respectively. Applying \eqref{eq:fix} and
\eqref{eq:move} to these finitely many vectors and using that the
$V_n$'s are unitaries, we get the required estimates for $n$ large
enough.

Fix $k\geq1$ and put $B=Q_k*A$, $\psi=\ph|_B$ and $H=L^2(B,\psi)$.
By reindexing the free components of $Q_k$, we see that
$(Q_k,\ph|_{Q_k})\cong(P,\ph_P)\cong(\Prr,\prr)$. Applying
Lemma~\ref{lem:part} to the minimal projections of $A_k$, we get
a sequence of unitaries $w_n\in\U(B)$ such that:
\[
    w_nA_kw_n^*\subset Q_k \;\; \text{and} \;\;
    \delta_n:=\|w_n\Om_\psi-\Om_\psi w_n\|\longrightarrow0.
\]
The unitary $w_nJ_\ph w_nJ_\ph$ implementing $\Ad(w_n)$ in the
standard form of $M$ already gives the convergence in
\eqref{eq:move} for all $\eta\in L^2(A_k)$. Indeed, for all
$a\in A_k$, we have $w_naw_n^*\in Q_k\subset P$ and hence:
\[
  \dist(w_na\Om_\psi w_n^*,L^2(P))
  \leq\|w_na\Om_\psi w_n^*-w_naw_n^*\Om_\psi\|
  \leq\|a\|\delta_n.
\]
The difficulty is that conjugation by $w_n$ also moves the free
component $P_k$. We now use Lemma~\ref{lem:lift} to construct a second
automorphism which fixes $B$ pointwise and compensates for the
effect of this conjugation on $P_k$.

Since $M=B*P_k$ and $P_k$ is the free Araki--Woods factor associated
with $\lambda_\R^{\oplus k}$, we can use \eqref{eq:grading} with
$K=L^2(\R,\C^k)$. Identify $H\otimes K\otimes H$ with
$L^2(\R,H\otimes\C^k\otimes H)$. We define a unitary $U_n$ on
this space by:
\[
 (U_nf)(s)=
 \big(R(\sigma_s^\psi(w_n)^*)\otimes1\otimes
                                  L(\sigma_s^\psi(w_n))\big)f(s).
\]
Notice that $U_n$ acts on the right on the first copy of $H$ and
on the left on the last copy of $H$. Thus $U_n$ is $B$-$B$-bimodular.
Moreover, $\mathcal J$ exchanges these two copies of $H$, applies
$J_\psi$ to both and acts by complex conjugation on $\C^k$. Since
$J_\psi R(b^*)J_\psi=L(b)$ for all $b\in B$, we get
$\mathcal J U_n=U_n\mathcal J$. Finally, by \eqref{eq:modular-one}:
\[
    (\mathcal D^{\ii t}f)(s)
     =(\Delta_\psi^{\ii t}\otimes1\otimes\Delta_\psi^{\ii t})f(s-t).
\]
Conjugating $U_n$ by $\mathcal D^{\ii t}$ thus replaces
$\sigma_s^\psi(w_n)$ by
$\sigma_t^\psi(\sigma_{s-t}^\psi(w_n))=\sigma_s^\psi(w_n)$ in
both tensor factors. This explains the choice of $U_n$ and proves
that it commutes with $\mathcal D^{\ii t}$ for all $t\in\R$.

Let $W_n$ be the unitary obtained from $U_n$ in the proof of
Lemma~\ref{lem:lift} and put:
\[
             V_n=w_nJ_\ph w_nJ_\ph W_n.
\]
Since $W_n$ normalizes $M$ and fixes $B$ pointwise under conjugation,
we have:
\[
        V_nMV_n^*=M \;\; \text{and} \;\;
        V_nxV_n^*=w_nxw_n^* \;\; \text{for all } x\in B.
\]

Let us compute $V_n$ on the $m$-th summand of \eqref{eq:grading}.
Grouping the copies of $H$ together, we identify this summand with:
\[
     \HH_m=L^2\big(\R^m,H^{\otimes(m+1)}\otimes(\C^k)^{\otimes m}\big).
\]
For $\vec{s}=(s_1,\ldots,s_m)\in\R^m$, put $s_0=s_{m+1}=0$.
Omitting the multiplicity space $(\C^k)^{\otimes m}$ on which $V_n$
acts trivially, the action of $V_n$ at $\vec{s}$ is given by:
\begin{equation}\label{eq:action}
 \bigotimes_{j=0}^m \xi_j\ \longmapsto\
 \bigotimes_{j=0}^m
    \big(\sigma_{s_j}^\psi(w_n)\,\xi_j\,
                         \sigma_{s_{j+1}}^\psi(w_n)^*\big).
\end{equation}
Indeed, on the $j$-th interior copy of $H$, the left action comes
from applying $U_n$ at $s_j$ and the right action from applying it
at $s_{j+1}$. The left action on the first copy of $H$ and the right
action on the last one come from $w_nJ_\ph w_nJ_\ph$. For $m=0$
we simply get $\xi_0\mapsto w_n\xi_0w_n^*$ on $H$.

We claim that for every fixed $s\in\R$:
\begin{equation}\label{eq:mod}
 \|(\sigma_s^\psi(w_n)-w_n)\Om_\psi\|
 \leq C_s\delta_n
 \;\; \text{where} \;\;
 C_s=\sup_{\substack{r>0\\r\ne1}}
       \frac{|r^{\ii s}-1|}{|\sqrt r-1|}<\infty.
\end{equation}
Indeed, the quotient has limit $2|s|$ at $1$ and is bounded on the
complement of any neighbourhood of $1$. Since
$\Delta_\psi^{1/2}w_n\Om_\psi=J_\psi w_n^*\Om_\psi=\Om_\psi w_n$,
the spectral theorem gives:
\begin{align*}
 \|(\sigma_s^\psi(w_n)-w_n)\Om_\psi\|
   &=\|(\Delta_\psi^{\ii s}-1)w_n\Om_\psi\|\\
   &\leq C_s\|(\Delta_\psi^{1/2}-1)w_n\Om_\psi\|=C_s\delta_n.
\end{align*}
Applying $J_\psi$ and using \eqref{eq:mod}, we also get:
\[
 \|\Om_\psi\sigma_t^\psi(w_n)^*-w_n^*\Om_\psi\|
  =\|\sigma_t^\psi(w_n)\Om_\psi-\Om_\psi w_n\|
  \leq(C_t+1)\delta_n.
\]

Now let $b\in A_k$. Since $A_k\subset B^\psi$, we have
$b\Om_\psi=\Om_\psi b$. Adding and subtracting
$w_nb\Om_\psi\sigma_t^\psi(w_n)^*$ and using the two estimates
above, we get for all $s,t\in\R$:
\begin{align*}
 &\|\sigma_s^\psi(w_n)b\Om_\psi\sigma_t^\psi(w_n)^*
                            -w_nbw_n^*\Om_\psi\|\\
 &\quad\leq\|b\|\big(\|(\sigma_s^\psi(w_n)-w_n)\Om_\psi\|
             +\|\Om_\psi\sigma_t^\psi(w_n)^*-w_n^*\Om_\psi\|\big)\\
 &\quad\leq\|b\|(C_s+C_t+1)\delta_n.
\end{align*}

To conclude, notice that the decomposition of $L^2(P_k*A_k)$ is
obtained from \eqref{eq:grading} by replacing every copy of $H$
by $A_k\Om_\psi$. Indeed, in the reduced words the letters from $B$
now belong to $A_k$. Similarly, since $P=Q_k*P_k$, we obtain
$L^2(P)$ by replacing $H$ by $L^2(Q_k)$. For $L^2(P_k)$ we simply
replace $H$ by $\C\Om_\psi$.

Take $\xi_j=b_j\Om_\psi$ with $b_j\in A_k$ in \eqref{eq:action}.
For every fixed $\vec{s}\in\R^m$, the estimate above shows that
the difference between the vector on the right hand side of
\eqref{eq:action} and the vector
\[
        \bigotimes_{j=0}^m(w_nb_jw_n^*\Om_\psi)
               \in L^2(Q_k)^{\otimes(m+1)}
\]
tends to zero in norm. Indeed, one can replace the tensor factors
one at a time, since the norms of the $j$-th factors are bounded by
$\|b_j\|$. Tensoring both vectors with $f(\vec{s})$ for an arbitrary
$f\in L^2(\R^m,(\C^k)^{\otimes m})$, the square of the norm of their
difference is bounded by the integrable function
$4\|f(\vec{s})\|^2\prod_{j=0}^m\|b_j\|^2$. By dominated convergence
we get \eqref{eq:move} on a total set of vectors in $L^2(P_k*A_k)$.
If all $b_j$ are equal to $1$, the approximating vector is the
original vector. This gives \eqref{eq:fix} on a total set in
$L^2(P_k)$. Since the $V_n$'s are unitaries, both assertions follow
by density. Lemma~\ref{lem:approx} now gives $M\cong P$, as desired.
\end{proof}

\begin{proof}[Proof of Theorem~\ref{thm:main}]
Assume (1). Since $\core(N)$ is a factor, $N$ is of type $\III$.
Suppose that $\dim_\R K_s\geq2$. As $U=U_a\oplus U_s$, the algebra
$\FAW{U_s}$ embeds into $N$ with expectation, given by the canonical
state-preserving conditional expectation onto the corresponding
free component. Since the spectral measure of $U_s$ is singular
with respect to Lebesgue measure, this contradicts
\cite[Proposition~6.1(c)]{HJKN24}. Thus $\dim_\R K_s\leq1$. If
$K_a=\{0\}$, we would have $\dim_\R K_\R\leq1$ and $N$ would be
abelian. This proves $(1)\Rightarrow(2)$.

Assume (2). By Lemma~\ref{lem:ac}, we have
$(\FAW{U_a},\ph_{U_a})\cong(\Prr,\prr)$. If $K_s=\{0\}$, we are
done. Otherwise $U_s$ is a one-dimensional orthogonal representation
of $\R$ and is therefore trivial, since $\R$ is connected. Hence:
\[
          (N,\ph_U)\cong(\Prr,\prr)*(A,\tau)
            \cong(\FAW{\lambda+\delta_0,1},\ph_{\lambda+\delta_0,1}).
\]
Proposition~\ref{prop:hsv} gives $N\cong\Prr$, proving
$(2)\Rightarrow(3)$. Finally, $(3)\Rightarrow(1)$ follows from
\cite[Theorem~4.8]{Shl98}.

For the last assertion, let $\theta_1$ and $\theta_2$ be continuous
trace-scaling flows on $L\F\ot\B(\ell^2(\N))$ and suppose that the
corresponding crossed products $N_1$ and $N_2$ are free Araki--Woods
factors. By Connes--Takesaki duality \cite{CT77,Tak03}, we have:
\[
         \core(N_i)\cong L\F\ot\B(\ell^2(\N))
           \;\; \text{for } i=1,2.
\]
Thus $N_1\cong\Prr\cong N_2$. By the same duality, $\theta_1$ and
$\theta_2$ are cocycle conjugate. Since every unitary $1$-cocycle
for a trace-scaling flow is a coboundary
\cite[Theorem~XII.1.11]{Tak03}, the two flows are conjugate.
\end{proof}

\bibliographystyle{alpha}
\bibliography{Reff}

\end{document}